\documentclass[12pt]{amsart}

\usepackage[font=footnotesize]{caption}

\usepackage[T1]{fontenc}
\usepackage{times}
\usepackage[margin=1in]{geometry}

\usepackage{setspace}
\usepackage{mathpazo}
\usepackage[normalem]{ulem}

\usepackage{relsize}

\usepackage{hyperref}
\usepackage{amsmath}
\usepackage{amstext}
\usepackage{amsfonts}
 \usepackage{amssymb}
\usepackage{amsthm}
\usepackage[cmtip,all,matrix,arrow,tips,curve]{xy}
\usepackage{enumerate,mdwlist}

\usepackage{framed}
\newtheorem{theorem}{Theorem}[section]

\newtheorem{lemma}[theorem]{Lemma}

\newtheorem{corollary}[theorem]{Corollary}
\theoremstyle{definition}

\usepackage{thmtools, thm-restate}
\usepackage{bbm}
\usepackage{xcolor}
\usepackage{pst-node}

\usepackage{tikz-cd}

\numberwithin{equation}{section}
	
\usepackage[euler]{textgreek}

\newcommand{\afield}{k}

\newcommand{\mf}[1]{\mathfrak{#1}}
\newcommand{\group}[1]{{\mathbf #1}}

\newcommand{\Gal}{\text{Gal}}

\newcommand{\Gl}{\text{GL}}
\newcommand{\Sl}{\text{SL}}

\newcommand{\FrobEndo}{\pi}
\newcommand{\field}{F}

\DeclareMathOperator{\Norm}{N}
\DeclareMathOperator{\disc}{disc}
\DeclareMathOperator{\different}{diff}

\newcommand{\res}{\text{Res}}

\newcommand{\fin}{\mathrm{fin}}
\def\wnum{\widetilde{\#}}
\DeclareMathOperator{\Hom}{Hom}
\newcommand{\maxunram}{F_{\mf{p},m}}
\newcommand{\der}{\mathrm{der}}
\newcommand{\geom}{\mathrm{geom}}
\newcommand{\can}{\mathrm{can}}
\newcommand{\tama}{\mathrm{Tama}}
\newcommand{\gangross}{\mathrm{GG}}
\newcommand{\jsplit}{\mathrm{split}}

\newcommand{\one}{\mathbbm{1}}
\newcommand{\orbital}{\mathbb O}

\def\ff{{\mathbb F}}
\newcommand{\til}[1]{{\widetilde{#1}}}
\newcommand{\st}[1]{\left\{#1\right\}}
\DeclareMathOperator{\gl}{GL}
\def\aff{{\mathbb A}}
\DeclareMathOperator{\mat}{Mat}
\def\inv{^{-1}}
\newcommand{\norm}[1]{\left\|#1\right\|}
\def\cross{\times}
\def\iso{\cong}
\DeclareMathOperator{\aut}{Aut}
\def\units{^\cross}
\def\integ{{\mathbb Z}}
\DeclareMathOperator{\gal}{Gal}
\def\rat{{\mathbb Q}}
\newcommand{\abs}[1]{{\left|#1\right|}}
\DeclareMathOperator{\vol}{vol}
\newcommand{\oneover}[1]{\frac{1}{#1}}
\newcommand{\half}[1]{\frac{#1}{2}}
\DeclareMathOperator{\frob}{Fr}
\DeclareMathOperator{\ord}{ord}
\DeclareMathOperator{\rank}{rank}
\DeclareMathOperator{\im}{im}
\DeclareMathOperator{\coker}{coker}
\newcommand{\rest}[1]{|_{#1}}
\def\tensor{\otimes}
\def\proj{{\mathbb P}}

\author{Jeffrey D. Achter}
\address{Colorado State University, Department of Mathematics,
 Fort Collins, CO 80523,
 USA}
\email{j.achter@colostate.edu}

\author{Amie Lightfoot}
\address{St.~Mary's Academy, 4545 S University Blvd, Englewood, CO 80113}
\email{abray@smanet.org}

\title{The size of the isogeny class of an ordinary Drinfeld module over a finite field}

\begin{document}
\begin{abstract}
We give a product formula for the size of the isogeny class of an ordinary Drinfeld module $\phi$ of finite characteristic over a finite field.  
The local terms involve only counts of matrices whose characteristic polynomial is the Weil polynomial of $\phi$.
\end{abstract}
\maketitle

\section{Introduction}

We consider a counting problem for Drinfeld modules over a finite
field, as follows.  Fix a finite field $\ff_q$, the polynomial ring $A
= \ff_q[T]$, a maximal ideal $\mf p$ of $A$ and a finite field $k$
equipped with a map $A \to A/\mf p \hookrightarrow k$.  Now let $\phi$
be a Drinfeld $A$-module over $k$, and let $I(\phi)$ be its isogeny
class.  Then $I(\phi)$ is a finite set, and we let $\wnum I(\phi)$ be
the cardinality of this isogeny class, where each element is given
weight inverse to the size of its automorphism group.

On one hand, enumerating $I(\phi)$ is intrinsically interesting \cite{KaremakerKatenPapikian,yu}.  Perhaps not surprisingly, this classification goes through
a sort of class-group construction for certain endomorphism rings
which arise.

On the other hand, almost twenty years ago, Gekeler discovered a
charming product formula, in the case where $\phi$ has rank two \cite{gek}.  For
each place $\mf v$ of $F := \operatorname{Frac} A$ he defines a local quantity
$\nu_{\mf v}(\phi)$; if $\mf v\not = \infty$, then $\nu_{\mf v}(\phi)$
  is defined as a weighted proportion of certain matrices in
  $\Gl_2(F_{\mf v})$.  He is then able to show that $\wnum I(\phi)=
  \prod_{\mf v} \nu_{\mf v}(\phi)$.  Ultimately, his proof goes
  through the analytic class number formula; he recognizes $\wnum
  I(\phi)$ as a class number, computes it using an Euler product, and
  then interprets each factor as a matrix count.

  Our goal in the present note is to give a generalization of
  Gekeler's formula which works in arbitrary rank, without recourse to
  class numbers.  Stating our result requires some modest assumptions
  and, inevitably, additional notation.

So, throughout the paper we insist that $\phi$ is a Drinfeld module of
rank $r$ such that $E := \operatorname{End}(\phi)\otimes F$ is a separable field extension of $F$.
As a finite extension of $F$, it is the function field of a smooth
projective curve $C$ of genus $g_E$, and has a single place $\til\infty$ lying over
$\infty$.  Let $f$ be the residue degree at $\infty$,  $f =
[\kappa(\til\infty): \ff_q]$, and let $q_E$ be the cardinality of the
algebraic closure of $\ff_q$ in $E$.

The isogeny class of $\phi$ is determined by its characteristic
polynomial of Frobenius $P_\phi(x)$, and the Frobenius endomorphism generates an
order $A[\pi] \subset \mathcal O_E$ isomorphic to $A[x]/P_\phi(x)$.  Our assumption on $\operatorname{End}(\phi)$ is equivalent to insisting that $P_\phi(x)$ is irreducible and separable.

If $\mf l\not \in \st{\mf p, \infty}$, set
\begin{align}
\label{E:introdefgekeler}
  \nu_{\mf l}(\phi) &= \lim_{n\to\infty}\frac{\#\st{ \gamma \in \gl_r(A_{\mf
        l}/\mf l^n):  \operatorname{charpoly}(\gamma) \equiv P_\phi
      \bmod \mf l^n}}{\#
    \gl_r(A_{\mf l}/\mf l^n)/\#(\aff^{r-1}\times \mathbb G_m)(A_{\mf
      l}/\mf l^n)}  \\
  \intertext{and at the characteristic $\mf p$ set}
    \nu_{\mf p}(\phi) &= \lim_{n\to\infty} \frac{\#\st{ \gamma \in \mat_r(A_{\mf
        p}/\mf p^n):  \operatorname{charpoly}(\gamma) \equiv P_\phi
        \bmod \mf p^n}}{\#
    \gl_r(A_{\mf p}/\mf p^n)/\#(\aff^{r-1}\times \mathbb G_m)(A_{\mf
      p}/\mf p^n)}.
\end{align}

\begin{theorem}
  \label{T:main}
  Suppose that either $\phi$ is ordinary or that $k = A/\mf p$.  Then
  \begin{equation*}
      \label{E:main}
  \wnum I(\phi) = \#(\mathcal O_E/ A[\pi]) \frac{f q^f}{q^f-1} q_E^{g_E-1} \prod_{\mf l <
    \infty} \nu_{\mf l}(\phi).
  \end{equation*}
\end{theorem}

Laumon, in the course of analyzing the cohomology of Drinfeld modular varieties \cite{lau}, developed an expression for $\wnum I(\phi)$ in terms of a certain orbital integral on $\gl_r$.  Broadly, we deduce Theorem \ref{T:main} by recognizing each  local term \eqref{E:introdefgekeler} as computing a certain integral on $\gl_r(A_{\mf l})$.  

The first-named author and colleagues deployed a similar strategy for analyzing isogeny classes of ordinary abelian varieties in \cite{AAGG}.  (Roughly speaking, the relationships between the present paper,  \cite{gek} and \cite{lau} are  parallel to those between \cite{AAGG}, \cite{gekecs} and \cite{kottwitz1992points}.)  In contrast to the abelian variety case, the local analysis here is somewhat simpler, insofar as conjugacy and stable conjugacy coincide for $\gl_r$ but not for $\operatorname{GSp}_{2g}$.  Having said that, the calculation of the global term (and, implicitly, the missing term at $\infty$) seems much more involved.

\subsection*{Acknowledgments}

Much of this work appeared as part of the second-named author's 2024 dissertation at Colorado State University. Both authors thank Julia Gordon for many enlightening conversations.

\section{Background and notation}

\subsection{$A$ and $E$}

We preserve the notation from the introduction: $A = \ff_q[T]$, and
all Drinfeld modules considered in this paper are $A$-Drinfeld modules
of characteristic $\mf p\not = (0)$.  (For basic
notions involving Drinfeld modules, we refer the reader to
\cite{papikian2023drinfeld}.)  Let $F
= \operatorname{Frac}(A)$, and let $\infty$ denote the place of $F$ corresponding to
$T\inv$.   Let $d = [A/\mf p:
  \ff_q]$, $m = [k:A/\mf p]$ and $n = dm = [k:\ff_q]$.    Throughout,
we will work with a fixed Drinfeld module $\phi$ of rank $r$ whose
characteristic polynomial of Frobenius $P_\phi(x)$ is separable; and
we will assume that either $m=1$ or that $\phi$ is ordinary.

For each maximal ideal $\mf l$ of $A$, let $A_{\mf l}$ be the
completion of $A$ at $\mf l$; it is the valuation ring of its fraction
field $F_{\mf l}$.  If $\mf n$ is a proper nonzero ideal of $A$, let
$\norm{\mf n} = \#(A/\mf n)$.  

Let $\mathbb A = \mathbb A_F$ be the ring of adeles of $F$.  (Context
will hopefully allow the reader to distinguish this from affine spaces
as appropriate.)  

Let $\aff^\infty$ be the finite
adeles, and similarly define $\aff^{\mf p}$ and $\aff^{\mf p,\infty}$
to be the rings of, respectively, prime-to-$\mf p$ and prime-to-$\mf
p$-and-$\infty$ adeles.  (Exchanging functoriality for clarity, we
will sometimes write $\aff_\fin$ for $\aff^\infty$.)
Furthermore, we let $\maxunram$ be the maximal unramified degree $m$
extension of $F_\mf{p}$ with Galois group $\Gal(\maxunram/F_{\mf{p}})
= \langle \sigma_{\mf{p}}\rangle$, where $\sigma_{\mf p}$ induces the
$q^d$-power map on residue fields.
If $X$ is a scheme over $A$ and $\mf l$ is a maximal ideal, then
for each positive integer $n$ there is a map of sets $\varpi_{X,\mf
  l,n} = \varpi_{n}: X(A_{\mf l}) \to X(A_{\mf l}/\mf l^n)$.  The
formation of such projections is, of course, compatible with morphisms
of $A$-schemes.

Let $E = \operatorname{End}(\phi)\otimes_AF$ be the endomorphism algebra of $\phi$.  Under our
hypothesis that $P_\phi(x)$ is separable, $E$ is a degree $r$
separable extension of $\field$, and there is a
unique place $\til\infty$ of $E$ over the place
$\infty$ of $F$.  Denote its residue degree $[\kappa(\til\infty):
  \ff_q]$ by $f$.

We let $\ff_{q_E}$ be the algebraic closure of $\ff_q$ in $E$; it is
the ring of global functions on the smooth projective curve $C$ of
genus $g_E$ with
function field $E$.

There is a  norm map $\Norm_{E/F}: E\units \to F\units$.  For $\mf
  v$ a place of $F$, and $\mf u$ a place of $E$ lying over $\mf v$,
 the norm
  induces a map $\Norm_{E_{\mf u}/F_{\mf v}}: E_{\mf u}\units \to
  F_{\mf v}\units$.  Moreover, if we let $E_{\mf v} = E\otimes_F
  F_{\mf v}$, then $E_{\mf v} \iso \oplus_{\mf u | \mf v} E_{\mf u}$,
  and we have a map $\Norm_{E_{\mf v}/F_{\mf v}}: E_{\mf v}\units \to
  F_{\mf v}\units$.

\subsection{$\group G$ and $\group M$}

Let $V \iso A^{\oplus r}$ be a free $A$-module of rank $r$, and let
$\group G = \aut(V) \iso \Gl_{r,A}$ and $\group M =
\operatorname{End}(V) \iso \operatorname{Mat}_{r,A}$.  Then $\group G$ is isogenous to the product of its center $\group Z \iso \mathbb G_{m,A}$ and its derived group $\group G^\der \iso \Sl_{r,A}$.
We will repeatedly use the facts
that in  general linear groups (over a field), rational and stable conjugacy coincide;
and that a regular semisimple conjugacy class is determined by its
characteristic polynomial (in the standard representation).  Moreover, $\group G^\der$ is semisimple and simply connected.

With this in mind, choose $\gamma_0 \in \group M(A) \cap \group
G(A[1/\mf p]) \subset \group G(F)$ with characteristic polynomial $P_\phi$.
Then under any identification of $V\otimes_A A_{\mf l}$ with $T_{\mf
  l}(\phi)$, $\gamma_0$ is conjugate to $T_{\mf l}(\FrobEndo)$; and
$\mf c(\gamma_0)$ represents the coefficients of $P_\phi$.

At $\mf p$, we work with the Dieudonn\'e
module $\mathbb D(\phi)$, as follows.  The Dieudonn\'e module of
$\phi$ is a free $A_{\mf p, m}$-module of rank $r$, equipped with a
$\sigma_{\mf p}$-linear endomorphism $\operatorname{Fr}_{\mf p}$.
Choose an isomorphism $\mathbb D(\phi) \iso A_{\mf p,m}^r$.  This
choice identifies $\operatorname{Fr}_{\mf p}$ with $\delta_0\in
\group G(F_{\mf p,m})$; any other choice yields an element $\sigma_{\mf
  p}$-conjugate to this $\delta_0$.  There is a norm map
$\operatorname{N}: \group G(F_{\mf p,m}) \to \group G(F_{\mf p,m})$; then
$\operatorname{N}(\delta_0)$ is conjugate to $\gamma_0$.

\subsection{Characteristic polynomials}

Since the derived group $\group G^\der \iso
\operatorname{SL}_r$ is split and simply connected, and since the
irreducible representations of $\operatorname{SL}_r$ are precisely the
exterior products of the standard representation, the general theory
of the Steinberg map has a simple presentation in our case.
The base of the Steinberg map is  $\group A_{\group G} \iso
\aff^{r-1}\times \mathbb G_m$, the space of characteristic polynomials,
and the Steinberg map is the morphism $\mathfrak c: \group G \to \group
A_{\group G}$ which sends an element to its characteristic polynomial.

Of course, the notion of characteristic polynomial extends to an arbitrary endomorphism of $V$, and we have a commutative diagram of schemes over $A$:
\[
\xymatrix{
  \group G \ar[d]^{\mf c} \ar[r] & \group M \ar[d]^{\mf c} \\
  \group A_{\group G} \iso \aff^{r-1}\times \mathbb G_m \ar[r] & \group A_{\group M} \iso \aff^r
    }
\]
Let $Y_\phi$ be the schematic fiber of $\group M$ over the point of
$\group A_{\group M}$ representing $P_\phi$, the characteristic polynomial of Frobenius of $\phi$.  Then for each $A$-algebra $\alpha:A \to B$, the $B$-points of $Y_\phi$ are
\[
Y_\phi(B) = \st{ \gamma \in \group M(B): \mf c(\gamma) = \alpha(P_\phi)}.
\]
If $\alpha(P_\phi(0))\in B\units$, then a matrix with characteristic polynomial $\alpha(P_\phi)$ is invertible, and thus
\[
Y_\phi(B) = \st{\gamma \in \group G(B): \mf c(\gamma) = \alpha(P_\phi)}.
\]

\subsection{Local ratios}
\label{SS:deflocalratios}

Inspired by \cite{gek}, for each maximal ideal $\mf l$ of $A$ we
introduce a limit of finite matrix proportions:
\begin{align}
  \nu_{\mf l}(\phi) &= \lim_{n\to\infty} \nu_{\mf l, n}(\phi)
  \intertext{where if $\mf l\not = \mf p$, we set}
\label{E:defgekelerell}  \nu_{\mf l, n}(\phi) &= \frac{\#\st{ \gamma \in \group G(A_{\mf
        l}/\mf l^n):  \mf c(\gamma) = \varpi_n(P_\phi)}}{\#
    \group G(A_{\mf l}/\mf l^n)/\#\group A_{\group G}(A_{\mf
      l}/\mf l^n)} \\
\label{E:redefgekelerl} &= \frac{\# Y_\phi(A_{\mf l}/\mf l^n)}{\#
    \group G(A_{\mf l}/\mf l^n)/\#\group A_{\group G}(A_{\mf
      l}/\mf l^n)}
\intertext{while at $\mf p$ we make the definition}
\label{E:defgekelerp}
  \nu_{\mf p, n}(\phi) &= \frac{\#\st{ \gamma \in \group M(A_{\mf
        p}/\mf p^n):  \mf c(\gamma) = \varpi_n(P_\phi)}}{\#
    \group G(A_{\mf p}/\mf p^n)/\#\group A_{\group G}(A_{\mf
      p}/\mf p^n)} = \frac{\# Y_\phi(A_{\mf p}/\mf p^n)}{\#
    \group G(A_{\mf p}/\mf p^n)/\#\group A_{\group G}(A_{\mf
      p}/\mf p^n)}.
\end{align}
This ratio is designed to measure the extent to which $P_\phi$ is more
or less likely to occur as a characteristic polynomial of an element
of $\group G(A_{\mf l})$.

\subsection{$\group T$}
Let $\group T$ be the centralizer of $\gamma_0$ in $\mathbf{G}$.
Since we have assumed that $P_\phi$ is separable, 
$\group T \iso \res_{E/F}\mathbb G_m$ is a maximal torus
of $\group G$, and $\group T(F) \iso E\units$.

The torus $\group T$ is determined by the structure of its character group
$X^*(\group T) \iso \integ^r$ as a $\gal(F)$-representation.  If $L$ is any extension field
of $F$, let $X^*(\group T)_L$ be the subgroup of $X^*(\group T)$ fixed
by $\gal(L)$.  In particular, $X^*(\group T)_F$ is free of rank one
over $\integ$, generated by the norm map $\Norm_{E/F}: E\units \to
F\units$.   Attached to the
Galois representation $X^*(\group T)$ is an $L$-function built out of an 
Euler product 
\[
L(s,X^*(\group T)) = \prod_{\mf v} L_{\mf v}(s, X^*(\group T)).
\]
Let $\group T^{(1)} = \ker \Norm_{E/F}$.  Then $\group T$
is isogenous to $\group T^{(1)}\times \mathbb G_m$.  This
decomposition induces an
isomorphism of Galois representations $X^*(\group T)\otimes \rat \iso
(X^*(\group T^{(1)})\otimes \rat) \oplus \rat$, and thus a factorization of
$L$-functions
\begin{equation}
  \label{E:factorL}
  L(s,X^*(\group T)) = L(s,X^*(\mathbb G_m)) L(s, X^*(\group T^{(1)})) =
  \zeta_F(s) L(s, X^*(\group T^{(1)})).
\end{equation}

\section{Measures and integrals}

\subsection{Measures on $\group T$}

We use an invariant top-degree differential form on $\group T$ to
define a measure, as follows.  On the split torus $\group T^\jsplit =
\mathbb G_m^r$, say with coordinates $x_1, \dots, x_r$, we have the
form $\omega_{\group T^\jsplit} = \bigwedge_{1\le i \le r} \frac{dx_i}{x_i}$.  Choose a
finite Galois extension $F'$ of $F$ which splits $\group T$ and an
isomorphism $s: \group
T_{F'} \iso \group T^\jsplit_{F'}$, and let $\omega_{\group
  T} = s^*\omega_{\group T^\jsplit_{F'}}$. This differential
form depends on the choice $s$, and typically does not descend to $F$.
Still, since the module of top-degree differentials $\wedge^r
X^*(\group T)$ has rank one, any other choice of $s$ yields a form
which differs at most by a sign, and $\abs{\omega_{\group T}}_{\mf v}$
is independent of the choice.  Moreover, integration against $\abs{\omega_{\group T}}_{\mf v}$
defines a Haar measure on $\group T(F_{\mf v})$ which is independent
of $s$.

In fact, compute the discriminant $\Delta_{E/F} = \disc(\mathcal O_E/A)$ by choosing an $A$-basis for $E$.  Then $\omega_{\group T}/\sqrt{\Delta_{E/F}}$ \emph{is} defined over $F$, and coincides almost everywhere with a differential form introduced by Gan and Gross.  In \cite[\S 5]{gangross}, the authors define a measure on $\group T(F_{\mf v})$ using the
canonical differential $\omega^\gangross_{\group T, \mf v}$, which is equal to $
\omega_{\group T}/\sqrt{\abs{D_{\group T, \mf v}}_{\mf v}}$ for a
factor $D_{\group T, \mf v}$ defined in \cite[\S
  4]{gangross}.   
In our setting, for finite places $\mf v$, $D_{\group T, \mf v} = \Delta_{E_{\mf v}/F_{\mf v}}$, and  we have $\abs{\omega_{\group T}}_{\mf v} = \sqrt{\abs{\Delta_{E/F}}_{\mf v}} \abs{\omega^\gangross_{\group T, \mf v}}_{\mf v}$  
  
  We resume our global study.  By the product formula, there is an equality
\[
\prod_{\mf v} \abs{\omega_{\group T}}_{\mf v} = \prod_{\mf v}
\abs{\omega_{\group T}/\Delta_{E/F}}_{\mf v}.
\]
Consequently, we may and do use $\omega_{\group T}$ to define the
global Tamagawa measure.
To ensure good
global convergence properties we weight this measure to obtain the
local Tamagawa measure
\begin{equation} 
\mu_{\group T,\mathfrak{v}}^\mathrm{Tama}:=L_{\mathfrak{v}}(1,X^*(\group T))\abs{\omega_{\group T}}_v.
\label{eq:definitionoflocaltamameas}
\end{equation}
By taking the product over finite places prime to $\mf p$ we obtain the Haar measure 
\begin{equation}
\mu_{\group T,\fin}^{\mathrm{Tama},\mathfrak{p}} :=
\prod_{\mathfrak{l} \neq \infty, \mathfrak{p}}
L_{\mathfrak{l}}(1,X^*(\group T))\abs{\omega_{\group T}}_{\mf l}
    \label{finiteprimetopmeasure}
\end{equation}
on $\group T(\mathbb{A}^{\mathfrak{p}, \infty})$. Similarly, the product measure 

$$\mu_{\group T,\fin}^\mathrm{Tama} : = \mu_{\group
  T,\fin}^{\mathrm{Tama}, p}\times \mu_{\group
  T,\mathfrak{p}}^\mathrm{Tama}$$ is a Haar measure on $\group
T(\mathbb{A}_\fin)$. By an abuse of notation, we also refer to the
quotient measure $\frac{\mu_{\group T,\fin}^\mathrm{Tama}}{\mu_F}$
(with $\mu_F$ the counting measure) on $\group T(\field)\backslash
\group T(\mathbb{A}_\fin)$ as $\mu_{\group T,\fin}^\mathrm{Tama}$.

\subsection{Measures on orbits}
\label{S:measuresonorbits}

Let $\mf v$ be a place of $F$.  We can define two different measures
on the $\group G(F_{\mf v})$ orbit of $\gamma_0$, as follows:

\begin{itemize}

  \item On one hand, this orbit is isomorphic to $\group T(F_{\mf
    v})\backslash \group G(F_{\mf v})$.  Let $\mu^\can_{\group G,\mf v}$
   be the Haar measure on $\group G(F_{\mf v})$ which gives measure one to
   $\group G(A_{\mf v})$, and let
   \[
   \mu^\tama_{\group G,\mf v} = \frac{\mu^\can_{\group G,\mf
       v}}{\mu^\tama_{\group T,\mf v}}.
   \]

\item On the other hand, this orbit is isomorphic to the fiber of
  $\mf c$ over $P_{\phi}$.  Recall that $\group A_{\group G} \iso
  \aff^{r-1}\times \mathbb G_m$; using these coordinates, let $\omega_{\group A_{\group G}} =
  dx_1\wedge \dots \wedge dx_{r-1} \wedge \frac{dy}{y}$.  Let $\omega_{\group
    G}$ be the canonical top-degree form of Gross \cite{grossreductive}.  Explicitly, view $\group G$ as an open subvariety of $\mat_r \iso \aff^{r^2}$, with coordinates $\st{m_{ij}: 1 \le i, j \le r}$ on the latter.  Let $dM = \wedge_{1 \le i, j \le r} dm_{i,j}$.  If $g \in \group G(F_{\mf v})$, then $g^*dM = \pm \det(g)^r\, dM$, and so
    \begin{equation}
        \label{E:defomegaG}
    \omega_{\group G} := \frac{dM}{\det(M)^r}
    \end{equation}
    is an invariant top-degree differential form on $\group G(F_{\mf v})$. One checks that it correctly assigns the volume $\#\group G(\ff_{\mf v})/ \norm{v}^{r^2}$ to $\group G(A_{\mf v})$ and so, up to a sign which disappears in the measure $\abs{\omega_{\group G}}$, it coincides with the form of Gross.
    
    Let
  $\omega_{\gamma_0}^\geom$ be the unique generator of the top
  exterior power of the cotangent bundle of the fiber $Y_\phi(F_{\mf v}) = \mf
  c\inv(P_{\gamma_0})$ such that
  \begin{equation}
    \label{E:defomegageom}
  \omega_{\group G} = \omega^\geom_{\gamma_0} \wedge \omega_{\group A_{\group
      G}};
  \end{equation}
  then $\omega^\geom_{\gamma_0}$ defines a measure $\mu^\geom_{\group
    G, \mf v} = \abs{\omega^\geom_{P_\phi}}_{\mf v}$ on this orbit.
\end{itemize}

Let $D(\gamma_0)$ denote the Weyl discriminant of $\gamma_0 \in \group
G(F)$ (or in any extension of $F$).

\begin{lemma}
  \label{L:fln}
On the orbit of $\gamma_0$ in $\group G(\field_{\mf v})$, we have an equality of measures
\begin{equation}
\label{E:fln}
\mu^{\mathrm{geom}}_{\group G, \mf v} = \abs{\det(\gamma_0)}_{\mf
  v}^{-\frac{r-1}{2}} \sqrt{\abs{D(\gamma_0)}_{\mf v}}
\vol_{\abs{\omega_{\group G, \mf v}}}(\group G(A_{\mf v})) L_{\mf
  v}(1,X^*(\group T)) \mu^{\mathrm{Tama}}_{\group G,\mf v}.
\end{equation}
\end{lemma}

\begin{proof}
The restriction of \eqref{E:fln} to $\group G^\der$ is
\cite[Prop.~3.29]{frenkel2010formule}; see also
\cite[Thm.~3.11]{jgorbint}.  As in \cite[\S 3.7]{jgorbint}, to extend
this result from $\group G^\der$ to $\group G$, it suffices to
understand, for elements  $\eta_z := z \operatorname{id} \in \group
Z(F_{\mf v})$ of the center and $g \in \group G^\der(\field_{\mf v})$,
the relation between $\mathfrak c(\eta_z g)$ and $\mathfrak c(g)$.
Since, for $1 \le i \le r-1$, $\operatorname{tr}(\wedge^i (\eta_z g))
= z^i \operatorname{tr}(\wedge^i(g))$, we find that $\eta_z$ scales
the measure by $\abs z_{\mf v}^{\sum_{1 \le i \le r-1} i} =
\abs{\det(\eta_z)}_{\mf v}^{(r-1)/2}$.  Since $\omega_{\group G}$ is invariant
under multiplication by $\eta_z$, $\abs{\omega^\geom_{\gamma_0,\mf v}}$ must scale by $\abs{\det(\eta_z)}^{-(r-1)/2}$ in order to preserve the equality of measures induced by the relation \eqref{E:defomegageom}.
\end{proof}

\subsection{Orbital integrals}

Laumon developed an explicit formula for the number of fixed points of
a Hecke operator, twisted by a power of Frobenius, acting on the geometric points of a
Drinfeld modular variety \cite[\S 3]{lau}.  This is expressed in terms
of a sum over isogeny classes of a certain adelic orbital integral.
In the special case where the Hecke operator is trivial, this orbital
integral counts the number of $\afield$-rational points of
the isogeny class.  Moreover, if we further assume that the given
isogeny class has commutative endomorphism algebra, 
then this description allows further simplification -- essentially
because every inner form of $\group T$ is isomorphic to $\group T$ --
and we are left with the following description.  If 
$\mu^\bullet$ is a measure on the orbit of $\gamma_0$ in $\group G(F_{\mf v})$,
and if $f$ is a function on $\group
G(F_{\mf v})$, let
\[
\orbital^\bullet_{\gamma_0, \mf v}(f) = \int_{\group T(F_{\mf v})
  \backslash \group G(F_{\mf v})} f(h\inv \gamma_0 h)\, d\mu^\bullet(h).
\]

\begin{theorem}[\cite{lau}]\label{T:orbitalformula} Let $\phi$ be a
  Drinfeld module over $k$ of finite characteristic $\mf p$, with
  endomorphism algebra $E$ a field separable over $F$.  Suppose that
  either $\phi$ is ordinary or that $m=1$, i.e., that $k = A/\mf
  p$. The weighted cardinality of the isogeny class of $\phi$ is
  \begin{align*}
    \wnum I(\phi) &= \vol_{\mu_{\group T,\fin}^\mathrm{Tama}} (\group
    T(F)\backslash \group T(\mathbb{A}_\fin)) \prod_{\mf l\not =
      \infty, \mf p} \orbital^\tama_{\gamma_0, \mf l}(\one_{\group G(A_{\mf
        l})}) \cdot \orbital^\tama_{\gamma_0, \mf p}(\one_{\group M(A_{\mf p})}).
  \end{align*}
\end{theorem}

\begin{proof}
  This is a special case of \cite[Theorem 3.6.5]{lau} -- our
  centralizer is a maximal torus, and thus there is no issue with
  transfer of measure.  The only
  differences are that we have replaced the adelic orbital integral
  \cite[(3.6.3)]{lau} with a product of local orbital integrals, and we
  have used the fundamental lemma \cite[Theorem 4.5.5]{lau} to replace
  a twisted orbital integral on  $\group G(F_{\mf p,m})$ with 
  a suitable orbital integral on $\group
  G(F_{\mf p})$.  See Lemma \ref{L:orbital} for details.
\end{proof}

\section{Local terms}

\subsection{Between geometric measure and point counts}

In this section, fix (and where possible, notationally suppress) a maximal ideal $\mf l$ of $A$ with $\mf l \not = \mf p$.

Briefly define auxiliary quantities
\begin{align*}
V_n(\phi) &= \varpi_n\inv(Y_\phi(A_{\mf l}/\mf l^n)) \\
&= \st{ \gamma \in \group G(A_{\mf l}):\varpi_n(\mf c(\gamma)) = \varpi_n(P_\phi)} \\
v_n(\phi) &= \frac{\vol_{\abs{\omega_{\group G}}}(V_n(\phi))}{\norm{\mf l}^{-rn}}.
\end{align*}

On one hand, the volumes $v_n(\phi)$ compute the orbital integral with respect to geometric measure: 
\begin{lemma}
  \label{L:geomasvolume}
We have
\[
\orbital^\geom_{\gamma_0}(\one_{\group G(A_{\mf l})}) = \lim_{n \to\infty} v_n(\phi).
\]
\end{lemma}

\begin{proof}
The proof of \cite[Prop.~A.6]{mayap} works here, too, without change, as long as one remembers that in the present context, $\dim \group A_{\group G} = r$.
\end{proof}

On the other hand, the volumes $v_n(\phi)$ are also, essentially, Gekeler ratios.

\begin{lemma}
  \label{L:volumeasgekeler}
For each $n$,
\[
v_n(\phi) = \frac{\#\group G(A_{\mf l}/\mf l)}{\norm{\mf l}^{r^2}\left(1- \frac 1{\norm{\mf l}}\right)} \nu_{\mf l, n}(\phi).
\]
\end{lemma}

\begin{proof}
Recall that $\dim \group G = r^2$.  Since 
\[
\vol_{\abs{\omega_{\group G}}}(V_n(\phi)) = \frac{\#Y_\phi(A_{\mf l}/\mf l^n)}{\norm{\mf l}^{r^2n}}
\]
\cite[Lemma~A.5]{mayap},
we find that
\begin{align*}
v_n(\phi) &= \frac{\#Y_\phi(A_{\mf l}/\mf l^n)}{\norm{\mf l}^{r^2n}\norm{\mf l}^{-rn}} \\
&= \frac{\#\group G(A_{\mf l}/\mf l^n)/\#\group A_{\group G}(A_{\mf l}/\mf l^n)}{\norm{\mf l}^{(r^2-r)n}}\cdot \nu_{\mf l, n}(\phi)
\intertext{using \eqref{E:redefgekelerl}.  Because $\group G$ and $\group A_{\group G}$ are smooth of respective dimensions $r^2$ and $r$, we may rewrite this as}
&= \frac{(\#\group G(A_{\mf l}/\mf l)/\#\group A_{\group G}(A_{\mf l}/\mf l)) \norm{\mf l}^{(n-1)(r^2-r)}}{\norm{\mf l}^{n(r^2-r)}} \nu_{\mf l, n}(\phi) \\
&= \frac{\#\group G(A_{\mf l}/\mf l)}{\norm{\mf l}^{r^2}(1-\oneover{\norm{\mf l}})}\nu_{\mf l, n}(\phi).
\end{align*}
  
\end{proof}

\begin{lemma}
  \label{L:lgekeler}
  If $\mf l\not \in \st{\mf p, \infty}$, then
  \[
  \nu_{\mf l}(\phi) = \left(1-\oneover{\norm{\mf
      l}}\right)\abs{\det\gamma_0}_{\mf l}^{-\half{r-1}}
  \sqrt{\abs{D(\gamma_0)}_{\mf l}} L_{\mf l}(1,X^*(\group T))
  \orbital^\tama_{\gamma_0}(\one_{\group G(A_{\mf l})}).
  \]
\end{lemma}
(In fact, for such $\mf l$, $\abs{\det\gamma_0}_{\mf l} = 1$; but it
will be convenient for our global application to preserve this
factor.)

\begin{proof}
  On one hand, using Lemmas \ref{L:geomasvolume} and \ref{L:volumeasgekeler} we see that
  \begin{align*}
    \orbital^\geom_{\gamma_0}(\one_{\group G(A_{\mf l})}) &= \lim_{n\to\infty} v_n(\phi) \\
    &= \frac{\#\group G(A_{\mf l}/\mf l)}{\norm{\mf l}^{r^2} (1-\oneover{\norm{\mf l}})} \lim_{n\to\infty} \nu_{\mf l, n}(\phi) \\
    &= \vol_{\abs{\omega_{\group G}}}\group G(A_{\mf l})
    \oneover{1-\oneover{\norm{\mf l}}} \nu_{\mf l}(\phi).
  \end{align*}
  On the other hand, since $\gamma_0 \in \group G(A_{\mf l})$,  Lemma \ref{L:fln} implies that 
  \[
\orbital^\geom_{\gamma_0}(\one_{\group G(A_{\mf l})}) = \sqrt{\abs{D(\gamma_0)}_{\mf l}}
  \vol_{\abs{\omega_{\group G}}}(\group G(A_{\mf l})) L_{\mf
    l}(1,X^*(\group T)) \orbital^\tama_{\gamma_0}(\one_{\group G(A_{\mf l})});
  \]
the result now follows.
\end{proof}

\subsection{At $\mathfrak{v} = \mathfrak{p}$}

We start by supplying the argument alluded to in Theorem
\ref{T:orbitalformula}.

In \eqref{E:florbital} below, the left-hand
side is the expression which arises in Laumon's \cite[Theorem
  3.6.5]{lau}, except that we have exploited the fact that the twisted
centralizer of $\delta_0$ is isomorphic to $T$ itself, since $T$
admits no nontrivial inner form.  Possibly after adjusting $\delta_0$
in its $\sigma_{\mf p}$-conjugacy class, we will assume that
$\Norm(\delta_0) = \gamma_0$, and that the twisted centralizer of
$\delta_0$ coincides with $\group T$.

Let
\[
D_m = \group G(A_{\mf p, m}) \operatorname{diag}(t_{\mf p}, 1, 1, \dots, 1)
\group G(A_{\mf p, m}) \subset G(F_{\mf p, m})
\]

\begin{lemma}
  \label{L:orbital}
  Suppose that either $\phi$ is ordinary or that $k = \ff_{\mf p}$.
  Let $\delta_0$ represent the $\sigma_{\mf p}$-conjugacy class of
  $\frob$.  Let $\mu^{\tama,m}$ be the quotient of the measure on $\group G(F_{\mf p, m})$
  which gives measure one to $\group G(A_{\mf p, m})$ by the Tamagawa
  measure on $\group T(F_{\mf p})$.  Then
  \begin{equation}
    \label{E:florbital}
  \int_{\group T(F_{\mf p})\backslash \group G(F_{\mf p,m})}
  \one_{D_m}(h\inv \delta_0 h^{\sigma_{\mf p}})\, d\mu^{\tama,m}(h) =
  \int_{\group T(F_{\mf p})\backslash \group G(F_{\mf p})}
  \one_{\group M(A_{\mf p})}(h\inv \gamma_0 h) d\mu^{\tama}(h).
  \end{equation}
\end{lemma}

\begin{proof}
We have chosen $\delta_0$ so that $\Norm(\delta_0) = \gamma_0$, and the fundamental lemma implies that they have matching integrals.  Somewhat more
  precisely, if $f_m$ is a function on $\group G(F_{\mf p, m})$,
  with base change $f$ a function on $\group G(F)$, then the integral
  of $f_m$ along the twisted orbit of $\delta_0$  agrees with the  
  integral of $f$  along the orbit of $\gamma_0$.  In the special case
  where $f_m = \one_{D_m}$, Laumon shows that the
  corresponding base change $f$ is a function he defines in
  \cite[Prop.~4.2.5]{lau}. The function $f$ is supported on $\group
  M(A_{\mf p})$; and if $\gamma \in \group M(A_{\mf p})$, then
  $f(\gamma)$ depends only on the nullity of the matrix
  $\varpi_1(\gamma)$; and if this nullity is one, then $f(\gamma) =
  1$.  Note that $\operatorname{nullity}(\varpi_1(\gamma)) \le
  \ord_{\mf p}\det(\gamma)$; but if $\ord_{\mf p}\det(\gamma)>0$, then
  $\operatorname{nullity}(\varpi_1)>0$, as well.

  Suppose that $\phi$ is ordinary.  Then exactly $r-1$ of the roots of
  $P_\phi(x)$ are $\mf p$-adic units.  Therefore, if $\gamma$ is an
  integral element with characteristic polynomial $P_\phi(x)$, then
  $\varpi_1(\gamma)$ has rank $r-1$, and 
  $f(\gamma)=1$.

  Suppose instead that $m=1$.    Since $\ord_{\mf p}\abs{P_\phi(0)} =
  m = 1$, it follows that if $\gamma$ is an integral
  element conjugate to $\gamma_0$, then $f(\gamma) = 1$.

  Thus, under the hypothesis that $\phi$ is ordinary or $m=1$, the
  functions $f$ and $\one_{\group M(A_{\mf p})}$ agree on the orbit of
  $\gamma_0$, and thus have the same integral.
  \end{proof}

Let $U_n(\phi)$ be the neighborhood of $P_\phi$ of radius $\norm{\mf p}^{-n}$ in every coordinate. Define $V_n(\phi)$ by
\begin{align*}
V_n(\phi) &= \mf c\inv(U_n(\phi)) \cap \group M(A_{\mf p})\\
&= \st{\gamma \in \group M(A_{\mf p}): \varpi_n(\mathfrak c(\gamma)) =
  \varpi_n(P_\phi)} \subset \group G(F_{\mf p})
\intertext{and let}
\bar{V_n}(\phi) &= \varpi_n(V_n(\phi)) \subset \group M(A_{\mf p}/\mf p^n).
\intertext{Then}
V_n(\phi) &= \varpi_{\group M,n}\inv(\bar{V_n}(\phi)).
\end{align*}

\begin{lemma}
    If $n\gg_m 0$, then 
    \[
    \vol_{\abs{\omega_{\group A_{\group G}}}}U_n(\phi) = \norm{\mf q} \norm{\mf p}^{-nr}.
    \]
\end{lemma}

\begin{proof}
    See \cite[Proof of Prop.A.12]{mayap}.
\end{proof}

\begin{lemma}
    If $n \gg_m0$, then
    \[
    \vol_{\abs{\omega_{\group G}}} V_n(\phi) = \# \bar{V_n}(\phi) \norm{\mf q}^r \norm{\mf p}^{-nr^2}.
    \]
\end{lemma}

\begin{proof}
    Since $V_n(\phi) = \varpi\inv_{\group M,n}(\bar{V_n}(\phi))$, we have
    \begin{align*}
        \vol_{\abs{\omega_{\group G}}} V_n(\phi) &= \sum_{\bar\gamma \in \bar{V_n](\phi)}} \vol_{\abs{\omega_{\group G}}} \varpi\inv_{\group M,n}(\bar\gamma).
    \end{align*}
    Now, if $n\gg_m 0$, and $\gamma \in V_n(\phi)$, then $\abs{\det(\gamma)}_{\mf p}  = 
    \abs{\det(\gamma_0)}_{\mf p} = \norm{\mf q}\inv$.  Using the definition \eqref{E:defomegaG} and the usual measure $dM$ on $\aff^{r^2}$, we see that
    \[
    \vol_{\abs{\omega_{\group G}}} V_n(\phi) = \# \bar{V_n}(\phi) \cdot \norm{\mf q}^r \norm{\mf p}^{-nr^2}.
    \]
\end{proof}

Recall that the local Gekeler factor at $\mf p$ is
\begin{align*}
\nu_{\mf p}(\phi) &= \lim_{n \to \infty} \nu_{\mf p, n}(\phi)
\intertext{where}
\nu_{\mf p, n}(\phi) &= 
\frac{\#\bar{V_n}(\phi)}{\#\group G(A_{\mf p}/\mf p^n)/\#\group A_{\group G}(A_{\mf p}/\mf p^n)}.
\end{align*}

\begin{lemma}
  \label{L:pgekeler}
    The Gekeler ratio at $\mf p$ is related to the geometric orbital
    integral by
    \[
\orbital^\geom_{\gamma_0}(\one_{\group M(A_{\mf p})}) = \norm{\mf q}^{r-1}\vol_{\abs{\omega_{\group
          G}}_{\mf p}}\group G(A_{\mf p}) \oneover{1-\oneover{\norm{\mf p}}}
    \nu_{\mf p}(\phi).
    \]
\end{lemma}

\begin{proof}
    By definition of the geometric measure,
    \begin{align*}
\orbital^\geom_{\gamma_0}(\one_{\group G(A_{\mf p})})
 &= \lim_{n\to\infty}\frac{
          \vol_{\abs{\omega_{\group G}}}
          V_n(\phi)}{\vol_{\abs{\omega_{\group A_{\group G}}}} U_n(\phi)} \\
        &= \lim_{n\to\infty}\frac{\norm{\mf q}^r \norm{\mf p}^{-nr^2}}{\norm{\mf q} \norm{\mf p}^{-nr}} \# \bar{V_n}(\phi) \\
        &= \norm{\mf q}^{r-1} \lim_{n\to\infty} \norm{\mf p}^{n(r-r^2)} \# \bar{V_n}(\phi).
    \end{align*}
    Having secured this, we evaluate the Gekeler ratio as
    \begin{align*}
      \nu_{\mf p}(\phi) &= \lim_{n\to\infty}\frac{\#
        \bar{V_n}(\phi)}{\# \group G(A_{\mf p}/\mf p^n)/\# \group
        A_{\group G}(A_{\mf p}/\mf p^n)} \\
    &= \lim_{n\to\infty}\frac{\#\group A_{\group G}(A_{\mf p}/\mf
        p^n)}{\#\group G(A_{\mf p}/\mf p^n)} \# \bar{V_n}(\phi) \\
&= \lim_{n\to\infty}\frac{\#\group A_{\group G}(A_{\mf p}/\mf
        p)}{\#\group G(A_{\mf p}/\mf p)} \frac{\norm{\mf
          p}^{r(n-1)}}{\norm{\mf p}^{r^2(n-1)}} \# \bar{V_n}(\phi)\\
&= \lim_{n\to\infty}\frac{\norm{\mf p}^r\left(\frac{\norm{\mf
            p}-1}{\norm{\mf p}}\right)}{\#\group G(A_{\mf p}/\mf p)/\norm{\mf p}^{r^2}} \frac{\norm{\mf
          p}^{r(n-1)}}{\norm{\mf p}^{r^2n}} \# \bar{V_n}(\phi)\\
&= \vol_{\abs{\omega_{\group G}}}(\group G(A_{\mf p}))\inv
      \left(1-\oneover{\norm{\mf p}}\right)\lim_{n\to\infty}\frac{\norm{\mf
          p}^{rn}}{\norm{\mf p}^{r^2n}} \# \bar{V_n}(\phi)\\
      \intertext{and thus}
      \frac{\orbital^\geom_{\gamma_0}(\one_{\group G(A_{\mf p})})}{\nu_{\mf p}(\phi)}
      &= \norm{\mf q}^{r-1} \vol_{\abs{\omega_{\group G}}}(\group
      G(A_{\mf p})) \oneover{1-\oneover{\norm{\mf p}}}.
\end{align*}
    
\end{proof}

\section{Global term}

The purpose of this section is to explicitly compute $\vol_{\mu^\tama_{\group T}}( \group T(F) \backslash \group
T(\aff_\fin))$, the global volume term.

\subsection{Preliminaries}

We have set $\group T
= \operatorname{res}_{E/F} \mathbb G_m$.  Recall that $X^*(\group T)_F$,
the group of $F$-rational characters of $\group T$, is generated by
the norm map $\Norm_{E/F}:\group T \to \mathbb G_m$.

If $S$ is a finite
set of places of $F$, then $\group T(\aff_S) \iso \aff_{E,\til
  S}\units$, where $\til S$ is the set of places of $E$ lying over
places of $S$.

Recall (e.g., \cite[\S I.5]{OesterleFrench}) that the Tamagawa measure on $\group T(\aff)$ is defined by,
essentially, taking the products of local measures $\mu^\tama_{\group
  T,\mf v}$, and then adjusting by a global term so that the resulting
measure is self-dual.  Since $\dim \group T = r$, $\rank X^*(\group T)_F =
1$, and $F$ is the function field of a curve of genus zero, the construction ultimately yields
\begin{align*}
\mu^\tama_{\group T(\aff)} &= q^{r} {\rho_{\group T}^*}\inv \prod_{\mf v}
\mu^\tama_{\group T,\mf v} \\
&= q^r {\rho_{\group T}^*}\inv \prod_{\mf v} L_{\mf v}(1,X^*(\group T))
\abs{\omega_{\group T}}_{\mf v}
\intertext{where the (algebraic) residue $\rho_{\group T}^*$ is}
\rho_{\group T}^* &= \lim_{s \to 1} (1-q^{1-s})L(s, X^*(\group T)).
\end{align*}

We start with the following elementary observation, which essentially
comes down to the classical result of F.~K. Schmidt that a geometrically
irreducible curve over a finite field has a divisor of degree one.
\begin{lemma}
  \label{L:valuegroup}
  Let $S$ be a (possibly empty) finite set of places of $F$.  Consider
  the group homomorphism
\[
\xymatrix{
  \group T(\aff_S) \ar[r] \ar@/^2pc/[rr]^<>(0.5){\alpha_S}& \Hom_{\integ}(X^*(\group T)_F, q^\integ)
  \ar[r]^-\sim & q^\integ \\
  (x_{\mf v}) \ar@{|->}[r] & (\chi \mapsto \prod_{\mf v}
  \abs{\chi(x_{\mf v})}_{\mf v}) \ar@{|->}[r] & \prod_{\mf v}
  \abs{\Norm_{E_{\mf v}/F_{\mf v}}(x_{\mf v})}_{\mf v}}.
\]
Then
\[
\im(\alpha_S) = q^{[\ff_{q_E}:\ff_q]\integ}.
\]
\end{lemma}

\begin{proof}
  The image $\im(\alpha_S)= q^{a\integ}$ is the value group of norms
  of elements of $\aff\units_{{E,S}}$.  By considering the images of uniformizers at
  various places of $E$, we see that $a = \gcd_{\mf u}[\kappa(\mf
    u):\ff_q]$, where $\mf u$ ranges over places of $E$ distinct from
  $S$ and $\kappa(\mf u)$
  is the residue field at $\mf u$.  Let $C$ be the
  smooth projective irreducible curve over $\ff_{q_E}$ with function field $E$, and let $C_S$ be
  the quasiprojective curve obtained by deleting the closed
  subscheme which is the support of the places of $E$ lying over $S$.  The Hasse--Weil bound implies that
  for $m \gg 0$, $C_S$ has  points 
with residue degree
  $m$ over $\ff_{q_E}$.  The result now follows by considering
  sufficiently large $m$ and $m+1$.
\end{proof}

Let $\alpha = \alpha_\emptyset$.  The adelic norm one torus is
\[
\group T(\aff)^1 := \ker(\alpha),
\]
and we have an exact sequence
\begin{equation}
  \label{D:deftamagawameasure}
\xymatrix{
0 \ar[r] & \group T(\aff)^1 \ar[r] & \group T(\aff) \ar[r]^\alpha &
q^\integ \ar[r] & \integ/[\ff_{q_E}:\ff_q] \ar[r] & 0.
}
\end{equation}
The Tamagawa measure $\mu^{\tama,1}_{\group T}$ on $\group T(\aff)^1$
is defined by decomposing $\mu^\tama_{\group T} = \mu_{\group T}^{\tama,1} \otimes (\abs{\coker(\alpha)}\mu_{\mathrm{discrete}})$, i.e.,
\begin{equation}
  \label{E:deftamagawa1}
  \mu_{\group T}^{\tama,1} = \oneover{[\ff_{q_E}:\ff_q]} \mu^\tama_{\group T}\rest{\group T(\aff)^1}
\end{equation}
\cite[I.5.10-11]{OesterleFrench}.  By definition, the Tamagawa
number of $\group T$ is $\tau(\group T) = \mu^{\tama,1}_{\group
  T}(\group T(\aff)^1/\group T(F))$.  Because $\group T$ is a
restriction of scalars torus, we have $\tau(\group T) = 1$.

By comparing $\group T(\aff)^1$ to $\group T(\aff_\fin)$, we will
ultimately compute the volume of the latter.
\begin{lemma}
\label{L:T1vsTfin}  
  The projection map
\[
\xymatrix{
  \group T(\aff)^1 \ar[r]^\beta & \group T(\aff_\fin) \\
  ((x_{\mf l}), x_\infty) \ar@{|->}[r] & (x_{\mf l})
}\]
induces  exact sequences
\begin{equation}
  \label{E:T1vsTfin}
  \xymatrix{
    0 \ar[r] & \mathcal O_{E,\til\infty}\units \ar[r] & \group T(\aff)^1
    \ar[r]^\beta \ar[r] & \group T(\aff_\fin) \ar[r] &
       {\integ}/{[\kappa(\til\infty):\ff_{q_E}] \integ} \ar[r] & 0\\
           0 \ar[r] & \mathcal O_{E,\til\infty}\units \ar[r] & \frac{\group T(\aff)^1}{\group T(F)}
    \ar[r]^\beta \ar[r] & \frac{\group T(\aff_\fin)}{\group T(F)} \ar[r] &
    \frac{\integ}{[\kappa(\til\infty):\ff_{q_E}] \integ} \ar[r] & 0.
  }
\end{equation}
\end{lemma}

\begin{proof}
The kernel of $\beta$ is the set of tuples with value one at each
finite place and norm one  at the infinite place, i.e., 

$$\ker(\beta) = \{ ((1_{\mathfrak{l}})_{\mathfrak{l}\neq\infty}, x_\infty):\abs{N_{E_{\tilde{\infty}}/\field_{\infty}}(x_{\infty})} = 1 \}. $$
 This kernel is isomorphic to the compact subgroup
 \begin{align*}
   \group T(\field_{\infty})^c & = \{ t \in
   \mathbf{T}(\field_{\infty}) : |\chi(t)|_{\mathfrak{\infty}} = 1 \text{
     for } \chi \in X^{*}(\mathbf{T})_{\field_{\infty}} \} \subset
   \mathbf{T}(\field_{\infty})
\intertext{described in detail in \cite{jgorbint}.  Since $E$ has a
  unique place over $\infty$, $X^*(\group T)_{F_\infty}$ is generated
  by $\Norm_{E/F}$.  An element of $E_{\til\infty}\units$ is integral
  if and only if its norm is integral, and thus}
\group T(\field_\infty)^c &= \mathcal O_{E,\til\infty}\units.
 \end{align*}

 We now consider the image $\im(\beta)$.  Suppose $(x_{\mf l})\in
 \group T(\aff_\fin)$.  Then $(x_{\mf l}) \in \im(\beta)$ if and only
 if there exists $x_{\infty} \in \group T(F_\infty) \iso
 E_{\til\infty}\units$ such that
 \[
 \prod_{\mathfrak{l}\neq\infty}
\abs{N_{E_\mathfrak{l}/\field_{\mathfrak{l}}}(x_{\mathfrak{l}})}_{\mathfrak{l}}
 \cdot \abs{N_{E_{\tilde{\infty}}/\field_{\infty}}(x_{\infty})}_{\infty} =
 1,
 \]
 which happens if and only if $\prod \abs{\Norm_{E_{\mf l}/F_{\mf
       l}}(x_{\mf l})}_{\mf l}$ is in the valuation group of
 $E_{\til\infty}\units$.  Since the former is given by $q^{a \integ}$
 with $a = [\ff_{q_E}:\ff_q]$ 
 (Lemma \ref{L:valuegroup} with $S = \st{\infty}$),
 while the latter is given by $q^{b\integ}$ with $b = f(E_{\til
   \infty}/F_{\infty})$ the residue degree $[\kappa(\til\infty):
   \kappa(\infty)] = [\kappa(\til\infty): \ff_q]$, we have 
 $\coker(\beta) \iso q^{a\integ}/ q^{b\integ} \iso
 \integ/(b/a)\integ$.

 The final exact sequence follows because the intersection of $\group T(F)$
 with $\mathcal O_{E,\til\infty}\units$ inside $\group T(\aff)$ is trivial.
\end{proof}

\begin{corollary}
  Let $\mu = \mu_\infty \tensor \mu_\fin$ be a factorization of a Haar measure on
  $\group T(\aff) = E_{\til\infty}\units \times \group 
  T(\aff_\fin)$. Endow $T(\aff)^1$ with the measure induced by
  \eqref{E:T1vsTfin} and the choices
  $\mu_\infty$ on $\mathcal O_{E,\til\infty}\units$ and $\mu_\fin$ on
  $\im(\beta)$.  Then
  \begin{equation}
    \label{E:muT1vsmuTfin}
\frac{ \mu(\group T(\aff)^1/\group T(F))}{\mu(\group
  T(\aff_\fin)/\group T(F))}
= \frac{\mu_\infty(\mathcal  O_{E,\til\infty}\units)}
{[\kappa(\til\infty):\ff_{q_E}]}.
  \end{equation}
\end{corollary}

\begin{proof}
  By the four-term exact sequence \eqref{E:T1vsTfin}, we have
  \[
  \mu(\group T(\aff)^1/\group T(F)) \cdot
     [\kappa(\til\infty):\ff_{q_E}] = \mu_\infty(\mathcal
     O_{E,\til\infty}\units) \mu_\fin(\group T(\aff_\fin)/\group
     T(F)).
     \]
\end{proof}

\subsection{Calculation of the global term}

Extend our measure $\mu^\tama_{\group T,\fin}$ to $\group T(\aff)$ by taking
the measure $\mu_\infty := \abs{\omega_{\group T}}_\infty$ at
$\infty$.
Then the true Tamagawa measure $\mu^{\tama,1}_{\group T}$ differs 
from  $\mu^\tama_{\group T,\fin}$ by a correction at $\infty$,
and a global term, and the weight $\abs{\coker(\alpha)}$ given to the discrete measure \eqref{E:deftamagawa1}:
\[
c := \frac{\mu^{\tama,1}_{\group T}}{\mu^\tama_{\group T,\fin}} = \frac{q^r
{\rho_{\group T}^*}\inv L_\infty(1,X^*(\group T))}{[\ff_{q_E}:\ff_q]}.
\]

\begin{lemma}
  \label{L:muinfty}
  We have
  \[
  \mu_\infty(\mathcal O_{E,\til\infty}\units) = L_\infty(1, X^*(\group
  T))\inv \sqrt{\abs{\Delta_{E_{\til\infty}/F_\infty}}_\infty}.
  \]
\end{lemma}

\begin{proof}
Let $\mu^\gangross_\infty$ be the measure on $\group T(F_\infty)$ obtained by
integrating against the canonical form $\omega^\gangross_{\group T}$.
Then $\mu^\gangross_\infty =
\mu_\infty/\sqrt{\abs{\Delta_{E_{\til\infty}/F_\infty}}_\infty}$
\cite[Ex.~2.8]{jgorbint}, and so it suffices to compute
$\mu^\gangross_\infty(\group T(\mathcal O_{F,\infty}))$.  By
\cite[Prop.~6.1(4)]{gangross}, this is the same as the volume of
$\mathbb G_m(\mathcal O_{E,\til\infty}) = \mathcal
O_{E,\til\infty}\units$ under the canonical measure on $\mathbb G_{m,
  E_{\til\infty}}$.  Since the residue field of $E_{\til\infty}$ has
cardinality $q^f$, this is simply $(1-q^{-f})$, which in turn is equal
to $L_\infty(1, X^*(\group T))\inv = \zeta_{E,\til\infty}(1)\inv$.
\end{proof}

\begin{lemma}
  \label{L:globalvolume}
  We have
  \begin{equation}
    \label{E:globalvolume}
  \mu^\tama_{\group T,\fin}(\group T(\aff_\fin)/\group T(F)) =
  q^{-r} \rho_{\group T}^* \frac{[\kappa(\til\infty):\ff_q]}{\sqrt{\abs{\Delta_{E_{\til\infty}/F_\infty}}_\infty}}.
  \end{equation}
\end{lemma}
\begin{proof}
  We compute:
  \begin{align*}
    1 = \tau(\group T)  &= \mu^{\tama,1}_{\group T}(\group T(\aff)^1/\group T(F)) \\
    &= c \mu^\tama_{\group T,\fin}(\group T(\aff)^1/\group T(F)) \\
    &=
    \frac{q^r {\rho_{\group T}^*}\inv L_\infty(1, X^*(\group
      T))}{[\ff_{q_E}:\ff_q]} \frac{\mu_\infty(\mathcal
      O_{E,\til\infty}\units)}{[\kappa(\til\infty):\ff_{q_E}]}
    \mu^{\tama}_{\group T,\fin}(\group T(\aff_\fin)/\group T(F)) \\
&=    \frac{q^r {\rho_{\group T}^*}\inv L_\infty(1, X^*(\group
      T))}{[\ff_{q_E}:\ff_q]}
    \frac{\sqrt{\abs{\Delta_{E_{\til\infty}/F_\infty}}_\infty}}{[\kappa(\til\infty):
        \ff_{q_E}] L_\infty(1, X^*(\group T))}
    \mu^{\tama}_{\group T,\fin}(\group T(\aff_\fin)/\group T(F)).    
  \end{align*}
  Now isolate $\mu^{\tama}_{\group T,\fin}(\group T(\aff_\fin)/\group T(F))$ to deduce \eqref{E:globalvolume}.

\end{proof}

\section{The final answer}

\subsection{Discriminants}

\begin{lemma}
  \label{L:Dweyltopoly}
  The Weyl discriminant of $\gamma_0$ is related to the (polynomial)
  discriminant of its characteristic polynomial by
  \[
D(\gamma_0) = (-1)^{\half{r(r-1)}}\det(\gamma_0)^{-(r-1)} \disc(P_\phi(x)).
  \]
\end{lemma}

\begin{proof}
This is presumably standard.   Let $\alpha_1, \dots, \alpha_r$ be the roots of $P_\phi(x)$ in any
 extension of $F$.  By definition, the Weyl discriminant is
 calculated as
 \begin{align*}
   D(\gamma_0) &= \prod_{1\le i\not= j \le r} \left(1-
   \frac{\alpha_i}{\alpha_j}\right) \\
   &= \prod_{1 \le i < j \le r}
   \left(1-\frac{\alpha_i}{\alpha_j}\right) \left(1
   -\frac{\alpha_j}{\alpha_i} \right) \\
   &= \prod_{1 \le i < j \le r} (-1)
   \frac{(\alpha_i-\alpha_j)^2}{\alpha_i\alpha_j} \\
   &= (-1)^{\binom{r}{2}} \det(\gamma_0)^{-(r-1)} \disc(P_\phi(x)).
 \end{align*}
\end{proof}

Let $A[\pi]\subset F$ be the order generated by the Frobenius
endomorphism; $A[\pi] \iso A[x]/P_\phi(x)$.  For any order $\mathcal O
\subseteq \mathcal O_E \subset E$, denote the corresponding
discriminant (ideal) by $\disc(\mathcal O/A) \subset A$; since $A$ is
a PID, it's harmless in the sequel to work with any generator of this
ideal.

\begin{lemma}
  \label{L:Dpolytomax}
  The discriminant of $P_\phi$ is related to the discriminant of
  $\mathcal O_E$ by
  \[
  \abs{\disc(P_\phi)}_\infty = \#(\mathcal O_E/A[\pi])^2
  \abs{\disc(\mathcal O_E/A)}_\infty.
  \]
\end{lemma}

\begin{proof}
 By definition, $\disc(P_\phi) = \disc(A[\pi]/A)$.  Now, $A[\pi]$ is a
 sub-order of the maximal order $\mathcal O_E$.  Since $A$ is a
 principal ideal domain, we may take the elementary divisors $c_1,
 \dots, c_r$ of $A[\pi]$ in $\mathcal O_E$.  Let $c$ be their product
 $c_1 \dots c_r$.  A standard calculation shows an equality of ideals
 in $A$
 \[
 \disc(A[\pi]/A) = c^2 \disc(\mathcal O_E/A).
 \]
 Now take $\abs{\cdot}_\infty$, and use the fact that
 \[
 \abs{c}_\infty = \#(A/cA) = \#(\mathcal O_E/ A[\pi]).
 \]
\end{proof}

\begin{lemma}
  \label{L:Dmax}
The discriminant of $\mathcal O_E$  and the local discriminant at
infinity $\Delta_{E_{\til\infty}/F_\infty}$ are related by
\[  \sqrt{\frac{\abs{\disc(\mathcal
      O_E/A)}_\infty}{\abs{\Delta_{E_{\til\infty}/F_\infty}}_\infty}} =
q_E^{g_E-1} q^r.
\]
\end{lemma}

\begin{proof}
Recall that $E$ is the function field of a smooth projective curve $C$
with field of constants $\ff_{q_E}$; it is endowed with a morphism
$w:C \to \proj^1$.  Let $\different(E/F)$ be the different of the
separable extension $E/F$, thought of as a divisor on $E$; it
decomposes as $\different(E/F) = \different(E/F)_{\til\infty} +
\different(E/F)_\fin$, aligned with the decomposition $C =
\st{\til\infty} \cup C^*$. Because the discriminant is the norm of the
different, we have
\begin{align*}
  w_* \different(E/F) &=
  w_*\different(E/F)_{\til\infty} + w_*\different(E/F)_\fin \\
  &= \Delta_{E_{\til\infty}/ F_\infty} + [\disc(\mathcal O_E/A)],
\end{align*}
where the last term is the discriminant ideal in $A$, 
thought of as a divisor on $\aff^1$.  Now, $w$ preserves $\ff_q$-degrees
of divisors, and the (polynomial) degree of a generator of
$\disc(\mathcal O_E/A)$ is the same the (divisor) degree of
$[\disc(\mathcal O_E/A)]$.  Consequently, we have
\[
\frac{\abs{\disc(\mathcal
    O_E/A)}_\infty}{\abs{\Delta_{E_{\til\infty}/F_\infty}}_\infty} =
q^{\deg  \disc(\mathcal O_E/A)} q^{\ord_\infty
  \Delta_{E_{\til\infty}/F_\infty}} = q^{\deg_{\ff_q}w_*\different(E/F)} = q^{\deg_{\ff_q}\different(E/F)}.
\]
We now invoke the Riemann-Hurwitz formula for not-necessarily-regular
extensions of function fields \cite[Thm.~3.4.13]{stichtenoth}.  Since
$\proj^1$ has genus $0$ and $[E:F] = r$, we find
\[
2g_E - 2 = \frac{r}{[\ff_{q_E}:\ff_q]}(-2) + \deg_{\ff_{q_E}} \different(E/F).
\]
Consequently,
\[
\deg_{\ff_q} \different(E/F) = [\ff_{q_E}:\ff_q] \deg_{\ff_{q_E}}\different(E/F) =
f(2g_E-2) + 2r,
\]
and so
\[
\sqrt{\frac{\abs{\disc(\mathcal
      O_E/A)}_\infty}{\abs{\Delta_{E_{\til\infty}/F_\infty}}_\infty}} =
q_E^{g_E-1} q^r.
\]
\end{proof}

\subsection{The proof}

\begin{proof}[Proof of Theorem \ref{T:main}]
At this point we can
compute, using previous work:

\begin{align*}
  \wnum I(\phi) &= \vol_{\mu^\tama_{\group T, \fin}}(\group T(F) \backslash \group
  T(\aff_\fin)) \prod_{\mf l< \infty} \mathcal O_{\mf
    l}^{\tama}(\gamma_0) \quad\text{(Theorem \ref{T:orbitalformula})}\\
  &= 
q^{-r} \rho_{\group T}^*
\frac{[\kappa(\til\infty):\ff_q]}{\sqrt{\abs{\Delta_{E_{\til\infty}/F_\infty}}_\infty}}
\prod_{\mf l<\infty} \mathcal O_{\mf
  l}^{\tama}(\gamma_0) \quad\text{(Lemma \ref{L:globalvolume})}\\
&=
q^{-r} \rho_{\group T}^* \frac{[\kappa(\til\infty):\ff_q]}{\sqrt{\abs{\Delta_{E_{\til\infty}/F_\infty}}_\infty}}
  \norm{\mf q}^{r-1} \mathlarger\prod_{\mf l <
    \infty}\frac{\abs{\det(\gamma_0)}_{\mf
      l}^{\frac{r-1}{2}}}{\sqrt{\abs{D(\gamma_0)}_{\mf l}}}
  \oneover{1-\norm{\mf l}\inv}L_{\mf l}(1, X^*(\group T))\inv \nu_{\mf
    l}(\phi)
  \intertext{by Lemmas \ref{L:fln}, \ref{L:lgekeler}
    and \ref{L:pgekeler}.  Using the product formula, we rewrite this
    as }
  &=q^{-r} \rho_{\group T}^* 
  \frac{[\kappa(\til\infty):\ff_{q}]}{\sqrt{\abs{\Delta_{E_{\til\infty}/F_\infty}}_\infty}}
  \norm{\mf q}^{r-1}\frac{\sqrt{\abs{D(\gamma_0)}_\infty}}{\abs{\det(\gamma_0)}_\infty^{\half{r-1}}}
  \mathlarger\prod_{\mf l < \infty}\frac{\zeta_{F,\mf l}(1)}{L_{\mf
      l}(1, X^*(\group T))}\nu_{\mf l}(\phi).
  \intertext{Consider the product of the terms in front of the Gekeler
    numbers.  After introducing the corresponding term at $\infty$,
    the product of terms $L_{\mf l}(1, X^*(\group T))\inv$ cancels out
    with the residue $\rho_T^*$, and we are left with the residue $\rho_{\mathbb G_m}^*$:}
  &=q^{-r} \rho_{\mathbb G_m}^* \norm{\mf q}^{r-1}
            [\kappa(\til\infty):\ff_{q}]
            \sqrt{\abs{\frac{D(\gamma_0)}{\Delta_{E_{\til\infty}/F_\infty}}}_\infty}
            \abs{\det(\gamma_0)}^{\half{1-r}}_\infty
              \frac{L_\infty(1,X^*(\group T))}{\zeta_{F,\infty}(1)}
              \mathlarger\prod_{\mf l<\infty} \nu_{\mf l}(\phi).\\
              \intertext{Let $f = [\kappa(\til\infty):\ff_q]$.  Then $\zeta_{F,\infty}(1) = L_\infty(1, X^*(\mathbb G_m)) = \frac{q}{q-1}$, while $L_\infty(1, X^*(\group T)) = L_\infty(1, X^*(\res_{E/F}\mathbb G_m)) = \frac{q^f}{q^f-1}$, so }
              &= f q^{-r} \norm{\mf q}^{r-1}\frac{q^f}{q^f-1}
              \sqrt{\abs{\frac{D(\gamma_0)}{\Delta_{E_{\til\infty}/F_\infty}}}_\infty}
            \abs{\det(\gamma_0)}^{\half{1-r}}_\infty
            \mathlarger\prod_{\mf l<\infty} \nu_{\mf l}(\phi) \\
              &= f q^{-r} \norm{\mf q}^{r-1}\frac{q^f}{q^f-1}
              \sqrt{\abs{\frac{\disc(P_\phi)}{\Delta_{E_{\til\infty}/F_\infty}}}_\infty}
            \abs{\det(\gamma_0)}^{{1-r}}_\infty
            \mathlarger\prod_{\mf l<\infty} \nu_{\mf l}(\phi) \quad
            \text{(Lemma \ref{L:Dweyltopoly})}\\
            \intertext{Because $\abs{\det(\gamma_0)}_\infty =
              \norm{\mf q} = q^{n}$, using Lemma \ref{L:Dpolytomax}}
              &= f q^{-r} \frac{q^f}{q^f-1}\#(\mathcal O_E/A[\pi])
              \sqrt{\abs{\frac{\disc(\mathcal O_E/A)}{\Delta_{E_{\til\infty}/F_\infty}}}_\infty}
                        \mathlarger\prod_{\mf l<\infty} \nu_{\mf l}(\phi) \\
              &= f q^{-r} \frac{q^f}{q^f-1}\#(\mathcal O_E/A[\pi]) q_E^{g_E-1}q^r
                        \mathlarger\prod_{\mf l<\infty} \nu_{\mf
                          l}(\phi)  \quad\text{(Lemma \ref{L:Dmax})}
\end{align*}
as claimed.

\end{proof}

\bibliographystyle{plainurl}
\bibliography{bib2}

\end{document}